\documentclass[11pt,a4paper,oneside,reqno]{amsart}
\usepackage[margin=27mm,top=28mm,bottom=28mm,footskip=28pt]{geometry}
\usepackage[T1]{fontenc}
\usepackage{lmodern}
\usepackage{mathtools,amssymb,booktabs,array}
\usepackage[round,authoryear]{natbib}
\usepackage{xurl}
\usepackage[hidelinks]{hyperref}
\usepackage[capitalize,noabbrev,nameinlink]{cleveref}

\renewcommand{\arraystretch}{1.12}
\renewcommand{\labelenumi}{(\theenumi)}
\providecommand{\doi}[1]{\href{https://doi.org/#1}{\nolinkurl{#1}}}
\theoremstyle{plain}
\newtheorem{theorem}{Theorem}
\newtheorem{lemma}[theorem]{Lemma}

\newtheorem{corollary}[theorem]{Corollary}
\theoremstyle{definition}
\newtheorem{definition}[theorem]{Definition}
\theoremstyle{remark}
\newtheorem{remark}[theorem]{Remark}

\crefname{remark}{Remark}{Remarks}
\Crefname{remark}{Remark}{Remarks}
\crefname{definition}{Definition}{Definitions}
\Crefname{definition}{Definition}{Definitions}
\crefname{example}{Example}{Examples}
\Crefname{example}{Example}{Examples}
\crefname{appendix}{Appendix}{Appendices}
\Crefname{appendix}{Appendix}{Appendices}
\hypersetup{pdftitle={Finite-dimensional estimation algebras of nonmaximal rank: structure and realizations of non-Yau type},pdfauthor={Jiayi Kang, Wenhui Dong, Stephen S.-T. Yau}}

\title{Finite-dimensional estimation algebras of nonmaximal rank: structure and realizations of non-Yau type}
\author{Jiayi Kang}
\address[Jiayi Kang]{Hetao Institute of Mathematics and Interdisciplinary Sciences (HIMIS),\newline Shenzhen 518000, Guangdong,~China}
\author{Wenhui Dong}
\address[Wenhui Dong]{School of Mathematics, Guangxi University, Nanning 530004, Guangxi,~China\newline Guangxi Academy of Artificial Intelligence, Nanning 530028, Guangxi,~China\newline The Center of Applied Mathematics of Guangxi, Guangxi University,\newline Nanning 530004, Guangxi,~China}
\author{Stephen S.-T.~Yau}
\address[Stephen S.-T.~Yau]{Department of Mathematical Sciences, Tsinghua University,\newline Beijing 100084,~China}

\makeatletter
\g@addto@macro\@setauthors{%
  \par\smallskip
  {\centering\footnotesize
  \href{mailto:kangjiayi@himis-sz.cn}{\texttt{kangjiayi@himis-sz.cn}}\quad
  \href{mailto:dongwh@gxu.edu.cn}{\texttt{dongwh@gxu.edu.cn}}\quad
  \href{mailto:yau@uic.edu}{\texttt{yau@uic.edu}}\par}}
\makeatother

\begin{document}
\begin{abstract}
Motivated by the search for exact finite-dimensional nonlinear
filters, we give a systematic construction of models with
finite-dimensional estimation algebras. Under suitable analytic
hypotheses, the bracket relations determine a finite system of
observation-driven equations for a local representation of the
unnormalized density. We study finite-dimensional estimation
algebras $E$ of smooth unit-diffusion models with state dimension
$n$ and linear rank $1\le r<n$. We assume that the
Duncan--Mortensen--Zakai drift operator spans $E$ modulo operators
of order at most one and that the latter have scalar commutators.
We prove that these operators form an ideal and classify such
ideals up to isomorphism by their Heisenberg and abelian components.
A single scalar observation suffices for every admissible ideal
type, regardless of rank. We fix $h(x)=x_1$, construct a linear
drift for each type, and prove exact generation by a controllability
test on operator coefficients. Every integer from $2r+2$ to
$n+r+2$ occurs as $\dim E$. An ideal type admits a non-Yau
realization, with a nonconstant Wong matrix, precisely when
$n-r\ge2$ and $\dim E<n+r+2$. For each such type, we construct
a globally Lipschitz nonlinear perturbation of the linear drift
that preserves the full estimation algebra up to isomorphism.
\end{abstract}
\maketitle

\section{Introduction}\label{sec:introduction}
Nonlinear filtering estimates the state of a stochastic system from
noisy observations, with applications in tracking, navigation, and
feedback control. A major milestone was the Kalman--Bucy
filter~\citep{kalmanbucy1961}, introduced in 1961 for continuous-time
linear systems. For Gaussian initial data and noise, it describes the
posterior distribution through a finite recursion for the conditional
mean and covariance. This makes estimation possible without retaining
the entire observation history and motivates the search for exact
finite-dimensional filters for nonlinear systems.

For diffusion models, the unnormalized conditional density satisfies
the Duncan--Mortensen--Zakai (DMZ) equation~\citep{zakai1969}.
Brockett~\citeyearpar{brockett1980} and Mitter~\citeyearpar{mitter1980} introduced
estimation algebras, generated by the DMZ drift and observation
operators, as a systematic approach to constructing finite-dimensional
filters. When repeated brackets generate only finitely many
independent operators, the Wei--Norman approach~\citep{weinorman1964,cohendelara}
can express this density locally as a product of operator exponentials
acting on the initial density, subject to suitable analytic hypotheses.
The observation path then enters through finitely many coefficients
whose evolution is determined by the bracket relations.
As \citet{mitter1982} explains, realizing the density evolution
and recovering a particular conditional statistic are distinct
problems. We address the algebraic step of finding models for
which the operators close in finite dimension.

The subsequent theory includes nonlinear finite-dimensional filters
of Bene\v{s}~\citeyearpar{benes1981}, Wong's sufficient matrix
condition~\citeyearpar{wong}, and structure theorems for exact estimation
algebras~\citep{dtwy1991}. Yau and collaborators ultimately established
the maximal-rank classification~\citep{yauhu2005}.
Here the linear rank counts independent homogeneous linear multipliers
in the algebra; maximal rank means that it equals the state dimension.
In the standard unit-diffusion setting, the classification gives an
explicit basis consisting of the DMZ drift operator, the identity,
the coordinate multipliers, and the corresponding drift-adjusted
derivatives. The operators of order at most 1 form a Heisenberg ideal
whose dimension is fixed by the state dimension. The theory also
forces affine observations and a constant Wong matrix.

Beyond maximal rank, Rasoulian and Yau~\citeyearpar{ry} constructed
finite-dimensional estimation algebras of nonmaximal rank.
Nonmaximal rank permits a departure from maximal-rank rigidity:
\emph{non-Yau} realizations, whose Wong matrices are nonconstant.
Shi, Chen, Dong, and Yau~\citeyearpar{scdy2017} constructed such models
in state dimension 3 and rank 1.
Jiao and Yau~\citeyearpar{jy2020} obtained smooth nonpolynomial Wong
entries in every state dimension of at least 3, for a family whose linear
rank is 2 less than the state dimension and whose algebra dimension is
2 less than twice the state dimension.
These examples reveal functional freedom in the antisymmetric drift
derivatives while retaining finite-dimensional Lie closure.

Jiao and Yau~\citeyearpar{jy2024}
proved affine structure for the rank-indexed Wong submatrix at
arbitrary nonmaximal rank, and for the full Wong matrix when the
rank is 1 below the state dimension.
Under the additional assumption of a constant Wong matrix,
Yu, Jiao, and Yau~\citeyearpar{yjy2024} classified this case in
arbitrary state dimension.
Jiao, Kang, and Shi~\citeyearpar{jks2025} survey these developments and
discuss open problems, including the general classification, the weak
Mitter conjecture on affine observations, and a conjecture on partially constant Wong structure.

For a given filtering model, the DMZ operators determine the
estimation algebra. The search for new finite-dimensional filters
suggests the converse problem of constructing a model from a
prescribed first-order ideal type. The observation dimension and
the linear rank play distinct roles. A single scalar observation
supplies one multiplier, but repeated brackets with the DMZ drift
operator can generate several independent linear multipliers.

We ask two questions. At fixed state dimension and linear rank,
which first-order ideal types can occur, and can each be realized
with a single scalar observation? For which types can we perturb
a linear drift to obtain a nonconstant Wong matrix while preserving
all bracket relations? Under the assumptions in
\cref{sec:structural-parameters}, we answer both questions for
smooth real unit-diffusion models.
\begin{enumerate}
\item \emph{Classification and systematic construction.}
\Cref{thm:conditional} classifies the first-order ideals by their
Heisenberg and abelian components. For each admissible type, we
construct a linear drift while observing only the first state
coordinate. We prove that the Lie algebra generated by the DMZ
drift operator and this single observation multiplier coincides
with the span of the proposed basis (\cref{thm:mixed-realization,cor:all-parameters}).
The construction attains every admissible algebra dimension and
gives the minimum state dimension for each type.

\item \emph{Non-Yau realizations and preservation of the Lie algebra.}
A type admits a non-Yau realization exactly when the co-rank is
at least two and the algebra dimension falls strictly below its
upper bound (\cref{thm:corank-count,thm:non-yau}). At co-rank two,
exactly two of the four types satisfy this criterion. For each
eligible type, we perturb the drift through the residual coordinates
while preserving the observation function and the entire bracket
table (\cref{lem:residual-preservation}). Whenever the local
Wei--Norman factorizations exist, corresponding ordered bases
therefore give the same coefficient equations for a given observation
path, although the operators acting on the initial density change.
\end{enumerate}

\Cref{sec:model,sec:family,sec:structure} present the structure theorem,
construction, and applications, respectively. Detailed structural
and generation proofs are given in the appendices.

\pagebreak[3]
\section{Structure of estimation algebras}\label{sec:model}
The linear rank counts the independent linear multipliers in
the algebra. How much of the algebra does this count determine?
We use the brackets among operators of order at most one to
identify the additional Heisenberg pairs and central directions,
then bound their number in terms of the co-rank.
\Cref{tab:notation} collects the notation.

\begin{table}[!htbp]
\centering
\caption{Notation used throughout the paper.}
\label{tab:notation}
\small
\setlength{\tabcolsep}{4pt}
\renewcommand{\arraystretch}{1.13}
\begin{tabular*}{\linewidth}{@{\extracolsep{\fill}}ll@{}}
\toprule
Notation & Definition\\
\midrule
$\mathbb{R}^k$ & Real Euclidean space, or the $k$-dimensional abelian Lie algebra in a direct sum.\\
$C_c^\infty(\mathbb{R}^n)$ & Smooth real-valued functions on $\mathbb{R}^n$ with compact support.\\
$\phi,\ 1,\ \mathbb{R}1$ & Multiplication by $\phi$, the identity and its real scalar multiples, respectively.\\
$\operatorname{span}_{\mathbb{R}},\ \operatorname{Lie}_{\mathbb{R}}$ & Real linear span and real Lie algebra generated by the indicated elements.\\
$x,\ \top,\ |\cdot|$ & $x=(x_1,\ldots,x_n)^\top$, with $\top$ denoting transpose and $|x|=(\sum_i x_i^2)^{1/2}$.\\
$\partial_i,\ \Delta$ & $\partial_i=\partial/\partial x_i$ and $\Delta=\sum_{i=1}^n\partial_i^2$.\\
$\operatorname{ad}_{L_0}$ & Bracket with $L_0$ on the left, e.g., $\operatorname{ad}_{L_0}x_i=[L_0,x_i]=\partial_i-f_i$.\\
$e_i^{(d)},\ I_d,\ \mathbf1_d$ & The $i$th coordinate vector in $\mathbb{R}^d$, the $d\times d$ identity and the column of $d$ ones.\\
$\delta_{ij}$ & Kronecker delta, equal to $1$ if $i=j$ and $0$ otherwise.\\
$E_{\le j}$ & Elements of $E$ of differential order at most $j$, including the zero operator.\\
$Z(\mathfrak a),\ \simeq$ & Center of the Lie algebra $\mathfrak a$ and isomorphism of real Lie algebras.\\
$r,\ c$ & Linear rank $r=r(E)$ and co-rank $c=n-r$.\\
$r_p,\ r_q$ & Observation Rank and Bracket-Generated Rank, respectively, with $r=r_p+r_q$.\\
$c_s$ & Central Co-rank, $\dim Z(E_{\le1})-1$.\\
$c_k$ & Pair Co-rank, the number of Heisenberg pairs beyond the $r$ coordinate pairs.\\
$c_d$ & Residual Co-rank, $c-2c_k-c_s$.\\
$Q$ & Residual drift matrix acting on the residual coordinates in block 6.\\
\bottomrule
\end{tabular*}
\end{table}

\subsection{Preliminaries}
Consider the filtering model
\begin{equation}\label{eq:filter}
 dX_t=f(X_t)\,dt+dW_t,\qquad dY_t=h(X_t)\,dt+dV_t,
\end{equation}
where $f:\mathbb{R}^n\to\mathbb{R}^n$ and $h:\mathbb{R}^n\to\mathbb{R}^p$
are smooth, and $W,V$ are independent standard Brownian motions
of dimensions $n,p$, respectively. We work on $C_c^\infty(\mathbb{R}^n)$,
identifying each smooth function with its multiplication operator.
Thus $1$ denotes the identity. We write $Z(\mathfrak a)$ for the
center of a Lie algebra $\mathfrak a$ and use $\mathbb{R}^k$ for
the $k$-dimensional abelian Lie algebra in a direct sum.

With $\partial_i=\partial/\partial x_i$ and
$\Delta=\sum_i\partial_i^2$, the Stratonovich DMZ drift operator is
\begin{equation}\label{eq:dmz}
 L_0:=\tfrac12\Delta-\sum_{i=1}^n f_i\partial_i
                   -\operatorname{div}f-\tfrac12|h|^2.
\end{equation}
Define the operators $D_i$, the function $\eta$ and the Wong matrix $\Omega$ by
\begin{equation}\label{eq:general-notation}
 D_i=\partial_i-f_i,\quad
 \eta=\operatorname{div}f+|f|^2+|h|^2,\quad
 \Omega_{ij}=\partial_i f_j-\partial_j f_i,
\end{equation}
so that $L_0=\tfrac12\sum_i D_i^2-\tfrac12\eta$.
The bracket calculations below are independent of analytic
questions such as uniqueness of measure-valued solutions of
the filtering equations \citep{crisanpardoux2026}.

\begin{definition}[Estimation algebra]\label[definition]{def:estimation-algebra}
The \emph{estimation algebra} of \eqref{eq:filter} is the real Lie
algebra $E=\operatorname{Lie}_{\mathbb{R}}\{L_0,h_1,\ldots,h_p\}$
generated by $L_0$ and the observation multipliers. The bracket
is the commutator, given by composition in the indicated order
minus composition in reverse order.
\end{definition}

We use the order filtration, indexed by integers $j\ge0$,
\begin{equation}\label{eq:order-filtration}
 E_{\le j}:=\{\,\text{operators in }E\text{ of order at most }j\,\}.
\end{equation}
In particular, $E_{\le0}$ consists of the multiplication operators in $E$.

A single sensor can generate an infinite-dimensional algebra.
For instance, the cubic sensor generates the full Weyl algebra
\citep[Example~2.1]{hm1982} and, under the hypotheses of
\citet{hazewinkelmarcussussmann1983}, admits no finite-dimensional
recursive filter for nonconstant state statistics. Projection filters approximate the conditional density
within a chosen family
\citep{azimi2005,armstrong2024,emzir2024}, such as Gaussian
mixtures for a cubic sensor \citep[Section~8.3]{armstrong2016}.
Our question concerns exact closure of the original operators.

\begin{definition}[Linear rank and co-rank]\label[definition]{def:rank-corank}
The \emph{linear rank} and \emph{co-rank} of an estimation algebra $E$
on $\mathbb{R}^n$ are defined by
\begin{equation}\label{eq:rank}
 r(E):=\dim\{v\in\mathbb{R}^n:v^\top x\in E\},\qquad c(E):=n-r(E).
\end{equation}
The estimation algebra $E$ has \emph{maximal rank} if $r(E)=n$, and
\emph{nonmaximal rank} if $r(E)<n$.
\end{definition}

Write $r=r(E)$ and $c=c(E)$.
The rank counts independent linear multipliers in $E$, including
those obtained by taking brackets. Thus $p=1$ can give any
$1\le r\le n$ (\cref{cor:all-parameters}). An orthogonal change
of coordinates makes $x_1,\ldots,x_r$ a basis of the space of
linear multipliers.

We write $\mathfrak h_{2d+1}$ for the Heisenberg algebra
with basis $1,x_i,\partial_i$ $(1\le i\le d)$ on $\mathbb{R}^d$. Its only
nonzero brackets, up to sign, are $[\partial_i,x_j]=\delta_{ij}1$.
Its center and derived algebra both equal $\mathbb{R}1$.
In the linear systems Lie algebra of polynomial differential operators
of total degree at most two, these generators span a Heisenberg
ideal \citep{hazewinkel}.
\begin{definition}[Yau and non-Yau realizations]\label[definition]{def:yau-type}
A filtering system \eqref{eq:filter} with finite-dimensional estimation
algebra is of \emph{Yau type} if
$f(x)=\nabla\Phi(x)+Ax+b$ for some
$\Phi\in C^\infty(\mathbb{R}^n;\mathbb{R})$, $A\in\mathbb{R}^{n\times n}$, and $b\in\mathbb{R}^n$.
Equivalently, the Wong matrix $\Omega(x)$ is constant on $\mathbb{R}^n$
\citep[Theorem~1]{yau1994}. Otherwise the system is of \emph{non-Yau type}.
\end{definition}

For linear-plus-gradient drifts, \citet{chiou1996} classified the
finite-dimensional estimation algebras of maximal rank. At lower
rank, Yau and non-Yau models can have isomorphic estimation algebras.

\subsection{Main structure theorem}\label{sec:structural-parameters}
Let $E$ be finite dimensional with $r\ge1$, allowing $r=n$
as a boundary case. Write $\operatorname{ad}_{L_0}$ for taking
the bracket with $L_0$ on the left. Its $k$th power means
$k$ iterations, with the zeroth power acting as the identity.
In the aligned coordinates, for $1\le i\le r$,
\[
 \operatorname{ad}_{L_0}x_i=[L_0,x_i]=\partial_i-f_i,\qquad
 [\partial_i-f_i,x_i]=1.
\]
Thus $1\in E$. The \emph{differential part} of
$a_0+\sum_i a_i\partial_i\in E_{\le1}$ is $\sum_i a_i\partial_i$.
The tuples $(a_1,\ldots,a_n)$ form a real vector space of functions
on $\mathbb R^n$, called the \emph{coefficient space}.
We impose two hypotheses.
\begin{enumerate}
\renewcommand{\theenumi}{H\arabic{enumi}}
\renewcommand{\labelenumi}{(\theenumi)}
\item\label{eq:order-condition}
$E=\mathbb{R} L_0\oplus E_{\le1}$ as a vector space.
\item\label{eq:scalar-commutator-assumption}
$[E_{\le1},E_{\le1}]=\mathbb{R}1$.
\end{enumerate}

At maximal rank, \citet{cohenrank1997} used an order restriction
similar to \eqref{eq:order-condition} to characterize the drift and
observation functions.

\begin{samepage}
By \eqref{eq:scalar-commutator-assumption}, each bracket in
$E_{\le1}$ is a scalar multiple of $1$. Since $1$ is central,
the scalar defines an alternating form $\omega$ on
$E_{\le1}/\mathbb R1$. Set
\begin{equation}\label{eq:scalar-commutator-form}
 c_s:=\dim\ker\omega,\qquad c_k:=\tfrac12\operatorname{rank}\omega-r,
\end{equation}
where $\ker\omega$ denotes the radical of $\omega$.

\begin{definition}[Structural parameters]\label[definition]{def:ideal-parameters}
The \emph{Central Co-rank} is $c_s=\dim Z(E_{\le1})-1$.
The \emph{Pair Co-rank} $c_k$ counts the Heisenberg pairs
beyond the $r$ coordinate pairs.
\end{definition}
\end{samepage}

\begin{theorem}[Main structure theorem]
\label[theorem]{thm:conditional}
Let $E$ be the finite-dimensional estimation algebra of
\eqref{eq:filter} with linear rank $r\ge1$. Assume
\eqref{eq:order-condition} and \eqref{eq:scalar-commutator-assumption},
and define $c_k,c_s$ by \eqref{eq:scalar-commutator-form}.
Then $E_{\le1}$ is an ideal, $c_k,c_s$ are nonnegative integers, and
\begin{equation}\label{eq:conditional-structure}
 E_{\le1}\simeq\mathfrak h_{2(r+c_k)+1}\oplus\mathbb{R}^{c_s},\qquad
 2c_k+c_s\le c(E).
\end{equation}
Furthermore, the full algebra and its center satisfy
\begin{equation}\label{eq:conditional-centers}
\begin{gathered}
 E=\mathbb{R} L_0\ltimes_{\operatorname{ad}_{L_0}} E_{\le1},\quad
 \dim E=2(r+c_k)+c_s+2,\\
Z(E_{\le1})\simeq\mathbb{R}1\oplus\mathbb{R}^{c_s},\\
 Z(E)=\ker\bigl(\operatorname{ad}_{L_0}|_{Z(E_{\le1})}\bigr).
\end{gathered}
\end{equation}
\end{theorem}

In the aligned coordinates, \cref{app:structure} also gives
\[
 E_{\le0}=\operatorname{span}_{\mathbb{R}}\{1,x_1,\ldots,x_r\}.
\]
Thus every observation is affine. Since $[E,E]\subseteq E_{\le1}$
and $[E_{\le1},E_{\le1}]=\mathbb{R}1$, the algebra $E$ is solvable.
\citet{wongstructure1987} obtained solvability under analyticity
and boundedness assumptions.

The ideal can be recovered directly from the observations.
Indeed,
\[
 E_{\le1}=\mathbb{R}1+
\operatorname{span}_{\mathbb{R}}\{\operatorname{ad}_{L_0}^{k}h_i:k\ge0,\ 1\le i\le p\}.
\]
The right-hand side is contained in $E_{\le1}$ and is invariant
under $\operatorname{ad}_{L_0}$. By \eqref{eq:scalar-commutator-assumption}, adjoining
$L_0$ gives a Lie algebra containing all the generators of $E$,
which proves equality.

\begin{remark}\label[remark]{rem:structural-parameters}
Define the \emph{Residual Co-rank} by
\begin{equation}\label{eq:corank-decomposition}
c_d:=c(E)-2c_k-c_s\ge0.
\end{equation}
\Cref{thm:conditional} gives the bounds
\begin{equation}\label{eq:universal-bounds}
 2r+2\le\dim E\le n+r+2,\quad
 1\le\dim Z(E_{\le1})\le c(E)+1.
\end{equation}
Each extra Heisenberg pair contributes two to $c$ and each
central direction modulo scalars contributes one.
In \cref{sec:mixed-realization}, the Residual Co-rank
$c_d=n+r+2-\dim E$ counts the coordinates that no element
of $E_{\le1}$ differentiates.
The isomorphism in \eqref{eq:conditional-structure} concerns abstract
Lie algebras and need not preserve multipliers. At maximal rank,
$c_k=c_s=c_d=0$, so $E_{\le1}\simeq\mathfrak h_{2n+1}$,
$\dim E=2n+2$ and $Z(E)=\mathbb{R}1$.
\end{remark}

To exhibit the $r$ coordinate pairs, note that for $i,j\le r$,
\[
 [\partial_i-f_i,\partial_j-f_j]=-\Omega_{ij},\qquad
 [\partial_i-f_i,x_j]=\delta_{ij}1.
\]
This block of $\Omega$ is constant by
\eqref{eq:scalar-commutator-assumption}. By skew-symmetry,
the $r$ operators
\[
 \partial_i-f_i-\tfrac12\sum_{j=1}^r\Omega_{ij}x_j,\qquad 1\le i\le r,
\]
commute with one another and their brackets with $x_j$ remain
$\delta_{ij}1$.
The $\omega$-orthogonal complement of these pairs in
$E_{\le1}/\mathbb{R}1$ contains $c_k$ further pairs and the
$c_s$-dimensional radical. No nonzero class in this complement
is represented by a multiplier.

At maximal rank this calculation covers the whole Wong matrix.
\citet{tang2000} derived its constancy from equations for its
entries. At lower rank, some $\partial_i-f_i$ can lie outside $E$, leaving
room for a nonconstant Wong matrix.

\section{Exact generation and non-Yau realizations}\label{sec:family}
The bound in \cref{thm:conditional} is also sufficient.
Given the numbers of Heisenberg pairs and central directions,
we construct a linear model with one scalar observation.
We then show how to introduce nonlinear drift terms without
altering the bracket relations.

\subsection{Unified construction and exact generation}
\label{sec:mixed-realization}
The main difficulty is to generate $c_k$ additional Heisenberg
pairs without increasing the linear rank. We combine a derivative
in one coordinate with multiplication by a different coordinate.

Fix $1\le r\le n$. The \emph{Observation Rank} $r_p$ counts the
independent linear multipliers observed directly. The
\emph{Bracket-Generated Rank} $r_q$ counts the additional independent
linear multipliers obtained from iterated brackets with $L_0$.
Choose
\begin{equation}\label{eq:mixed-dimensions}
\begin{gathered}
 r=r_p+r_q,\qquad n-r=2c_k+c_s+c_d,\\
 r_p\ge1,\qquad r_q,c_k,c_s,c_d\ge0.
\end{gathered}
\end{equation}
The six blocks in \cref{tab:coordinate-blocks} index the drift
matrix in \eqref{eq:mixed-drift-matrix}. Blocks 3 and 4 supply the
mixed pairs. Block 5 supplies derivatives central in the ideal.
Block 6 contains the variables available for nonlinear perturbations.
\begin{table}[!htbp]
\centering
\caption{Coordinate blocks in the unified construction.}
\label{tab:coordinate-blocks}
\small
\setlength{\tabcolsep}{4pt}
\begin{tabular*}{\linewidth}{@{\extracolsep{\fill}}clcl@{}}
\toprule
Block & Coordinates & Size & Role in the construction\\
\midrule
1 & $x_1,\ldots,x_{r_p}$ & $r_p$ & Directly observed multipliers\\
2 & $x_{r_p+1},\ldots,x_r$ & $r_q$ & Multipliers generated by Lie brackets\\
3 & $x_{r+1},\ldots,x_{r+c_k}$ & $c_k$ & Derivative terms of mixed operators\\
4 & $x_{r+c_k+1},\ldots,x_{r+2c_k}$ & $c_k$ & Multiplication terms and partners\\
5 & $x_{r+2c_k+1},\ldots,x_{r+2c_k+c_s}$ & $c_s$ & Derivatives central in $E_{\le1}$\\
6 & $x_{r+2c_k+c_s+1},\ldots,x_n$ & $c_d$ & Residual coordinates\\
\bottomrule
\end{tabular*}
\end{table}
Denote the residual coordinates by
\[
 x_{\mathrm{res}}=(x_{r+2c_k+c_s+1},\ldots,x_n)^\top\in\mathbb{R}^{c_d}.
\]

Write $I_d$ for the identity matrix, $e_i^{(d)}$ for the $i$th
standard basis vector, $\mathbf1_d$ for the vector of ones, and
let $J_d(\mu)$ be the
Jordan block with diagonal $\mu$ and superdiagonal ones. Set
$\kappa\ne0$ if $r_q>0$ to couple $x_1$ to block 2, and set
$\kappa=0$ otherwise. Take $\lambda_i\ne0$ for $1\le i\le r_p$.
Choose distinct $\mu_j>1$ for $1\le j\le c_k$ so that the rates $\pm\mu_j$ are
pairwise distinct and avoid $\pm1$ in
\eqref{eq:mixed-coefficient-matrix}.

Choose any \emph{residual drift matrix}
$Q\in\mathbb R^{c_d\times c_d}$ for the linear term
$Qx_{\mathrm{res}}$ in block 6. For each coordinate
$\ell$ in blocks 3, 5 and 6, take a smooth function
$g_\ell:\mathbb{R}^{c_d}\to\mathbb{R}$ of $x_{\mathrm{res}}$ alone. When $c_d=0$
these functions are constant. For the mixed blocks, put
\[
 \Lambda_{c_k}=\operatorname{diag}(\mu_1,\ldots,\mu_{c_k}),\qquad
 \nu_{c_k}=(I_{c_k}+\Lambda_{c_k})\mathbf1_{c_k}.
\]
Subscripts on zero vectors and matrices indicate their dimensions.
In these blocks, the model is
\begin{subequations}\label{eq:mixed-model}
\begin{equation}\label{eq:mixed-system}
\begin{aligned}
 f(x)&=A_{\kappa,c_k}x+
 \begin{pmatrix}
 0_{r_p}\\0_{r_q}\\
 (g_{r+j}(x_{\mathrm{res}}))_{j=1}^{c_k}\\0_{c_k}\\
 (g_{r+2c_k+a}(x_{\mathrm{res}}))_{a=1}^{c_s}\\
 (g_{r+2c_k+c_s+\alpha}(x_{\mathrm{res}}))_{\alpha=1}^{c_d}
 \end{pmatrix},\\
 h(x)&=Cx,\qquad
 C=\begin{pmatrix}\operatorname{diag}(\lambda_1,\ldots,\lambda_{r_p})
                      &0_{r_p\times(n-r_p)}\end{pmatrix}.
\end{aligned}
\end{equation}
The drift matrix is
\begin{equation}\label{eq:mixed-drift-matrix}
\begin{gathered}
 A_{\kappa,c_k}=\\
 {\setlength{\arraycolsep}{2pt}
 \begin{pmatrix}
 -I_{r_p}&\kappa e_1^{(r_p)}(e_1^{(r_q)})^\top
    &0&e_1^{(r_p)}\mathbf1_{c_k}^\top&0&0\\
 0&J_{r_q}(-1)&0&0&0&0\\
 -\nu_{c_k}(e_1^{(r_p)})^\top&\kappa\mathbf1_{c_k}(e_1^{(r_q)})^\top
    &\Lambda_{c_k}&\mathbf1_{c_k}\mathbf1_{c_k}^\top&0&0\\
 0&0&0&-\Lambda_{c_k}&0&0\\
 e_{c_s}^{(c_s)}(e_1^{(r_p)})^\top&0&0&0&J_{c_s}(0)&0\\
 0&0&0&0&0&Q
 \end{pmatrix}}.
\end{gathered}
\end{equation}
\end{subequations}
Omit empty blocks before evaluating any entries. Retain the block
numbers of \cref{tab:coordinate-blocks} and take empty sums to
be zero.

The coupling in the third block is easiest to see componentwise.
For $1\le j\le c_k$, the corresponding rows of blocks 3 and 4 give
\[
\begin{aligned}
 f_{r+j}&=f_1+\mu_j(x_{r+j}-x_1)+g_{r+j},\\
 f_{r+c_k+j}&=-\mu_j x_{r+c_k+j}.
\end{aligned}
\]
In the ambient algebra of differential operators,
\[
\begin{aligned}
 \operatorname{ad}_{L_0}\partial_{r+j}
    &=\mu_j\partial_{r+j},\\
 \operatorname{ad}_{L_0}x_{r+c_k+j}
    &=\partial_{r+c_k+j}+\mu_j x_{r+c_k+j}.
\end{aligned}
\]
The two terms with coefficient $\mu_j$ combine into a multiple of
$\partial_{r+j}+x_{r+c_k+j}$. This operator and
$\partial_{r+c_k+j}$ form the additional pair for index $j$.

\begin{theorem}[Exact generation]
\label[theorem]{thm:mixed-realization}
For any decomposition \eqref{eq:mixed-dimensions}, the estimation
algebra of \eqref{eq:mixed-model} has basis
\begin{equation}\label{eq:mixed-basis}
\begin{gathered}
 L_0,\quad 1,\quad x_i\ (1\le i\le r),\\
 \partial_1+\sum_{j=1}^{c_k}\partial_{r+j},\quad
 \partial_i\ (2\le i\le r),\\
 \partial_{r+j}+x_{r+c_k+j},\quad
 \partial_{r+c_k+j}\ (1\le j\le c_k),\\
 \partial_{r+2c_k+a}\ (1\le a\le c_s).
\end{gathered}
\end{equation}
The operators of order at most one form an ideal $E_{\le1}$ with
$[E_{\le1},E_{\le1}]=\mathbb{R}1$. Moreover,
\begin{equation}\label{eq:mixed-invariants}
\begin{gathered}
 E_{\le0}=\operatorname{span}_{\mathbb{R}}\{1,x_1,\ldots,x_r\},\quad r(E)=r,\\
 E_{\le1}\simeq\mathfrak h_{2(r+c_k)+1}\oplus\mathbb{R}^{c_s},\quad
 \dim E=2r+2c_k+c_s+2,\\
 Z(E_{\le1})=\operatorname{span}_{\mathbb{R}}
 \{1,\partial_{r+2c_k+1},\ldots,\partial_{r+2c_k+c_s}\},\\
 Z(E)=\begin{cases}
 \operatorname{span}_{\mathbb{R}}\{1,\partial_{r+2c_k+1}\},&c_s>0,\\
 \mathbb{R}1,&c_s=0.
 \end{cases}
\end{gathered}
\end{equation}
\end{theorem}

Closure shows that $E$ lies in the span of \eqref{eq:mixed-basis}.
For the reverse inclusion, \cref{app:mixed-generation} applies a
controllability test to the operator coefficients. With $r_p=1$, $r_q=r-1$ and $\lambda_1=1$, the
observation is $h(x)=x_1$. Linear combinations of
$\operatorname{ad}_{L_0}^k x_1$ for $k\ge0$ recover $x_1,\ldots,x_r$ and
all basis elements of order one. The bracket
$[\operatorname{ad}_{L_0}x_1,x_1]=1$ supplies the identity.
The test differs from the dual controllability test for
stochastic observability in \citet{kimmehta2024}.

\begin{remark}[Location of the nonlinear forcing]
\label[remark]{rem:forcing-location}
When $c(E)>0$, the coordinate $x_{r+1}$ belongs to block 3 if
$c_k>0$, block 5 if $c_k=0<c_s$, and block 6 if $c_k=c_s=0$.
Thus $g_{r+1}$ is available at every positive co-rank.
\end{remark}

The nonzero brackets within $E_{\le1}$, up to sign, are
\begin{equation}\label{eq:mixed-pairs}
\begin{gathered}
 \left[\partial_1+\sum_{j=1}^{c_k}\partial_{r+j},x_1\right]=1,\\
 [\partial_i,x_i]=1\qquad(2\le i\le r),\\
 [\partial_{r+c_k+j},\partial_{r+j}+x_{r+c_k+j}]=1
 \quad(1\le j\le c_k).
\end{gathered}
\end{equation}
Since the derivative vectors in \eqref{eq:mixed-basis} are
independent, no $x_{r+c_k+j}$ occurs separately as a multiplier
in $E$.

To see how $x_1$ generates the mixed pairs, write its bracket
with $L_0$ in the basis \eqref{eq:mixed-basis}. In the following
relations, $j$ and $\ell$ range from $1$ to $c_k$. Omit the term
in $\kappa$ if $r_q=0$ and the last derivative from block 5
if $c_s=0$.
\begin{equation}\label{eq:mixed-brackets}
\begin{aligned}
 &\operatorname{ad}_{L_0}x_1
   =\Bigl(\partial_1+\sum_j\partial_{r+j}\Bigr)+x_1-\kappa x_{r_p+1}\\
 &\hspace{4.5em}{}-\sum_j(\partial_{r+j}+x_{r+c_k+j}),\\
 &\operatorname{ad}_{L_0}\Bigl(\partial_1+\sum_j\partial_{r+j}\Bigr)\\
 &\quad=-\Bigl(\partial_1+\sum_j\partial_{r+j}\Bigr)
      +\lambda_1^2x_1+\partial_{r+2c_k+c_s},\\
 &\operatorname{ad}_{L_0}(\partial_{r+j}+x_{r+c_k+j})\\
 &\quad=\mu_j(\partial_{r+j}+x_{r+c_k+j})+\partial_{r+c_k+j},\\
 &\operatorname{ad}_{L_0}\partial_{r+c_k+j}
   =\partial_1+\sum_\ell\partial_{r+\ell}-\mu_j\partial_{r+c_k+j}.
\end{aligned}
\end{equation}
For $2\le i\le r_p$,
\begin{equation}\label{eq:brackets}
\begin{aligned}
 \operatorname{ad}_{L_0}x_i&=\partial_i+x_i,\\
 \operatorname{ad}_{L_0}\partial_i&=-\partial_i+\lambda_i^2x_i.
\end{aligned}
\end{equation}
When $r_q>0$, the remaining $r_q$ coordinate multipliers form
a chain. For $1\le a\le r_q$, put $i=r_p+a$. Then
\begin{equation}\label{eq:brackets-rank-chain}
\begin{aligned}
 \operatorname{ad}_{L_0}x_i&=\partial_i+x_i-
 \begin{cases}x_{i+1},&a<r_q,\\0,&a=r_q,\end{cases}\\
 \operatorname{ad}_{L_0}\partial_i&=-\partial_i+
 \begin{cases}
 \kappa\Bigl(\partial_1+\sum_j\partial_{r+j}\Bigr),&a=1,\\
 \partial_{i-1},&a>1.
 \end{cases}
\end{aligned}
\end{equation}
On $Z(E_{\le1})$, $\operatorname{ad}_{L_0}1=0$. If $c_s>0$,
the derivatives in block 5 satisfy
\begin{equation}\label{eq:brackets-hidden}
\begin{aligned}
 \operatorname{ad}_{L_0}\partial_{r+2c_k+1}&=0,\\
 \operatorname{ad}_{L_0}\partial_{r+2c_k+a}&=\partial_{r+2c_k+a-1}
 \quad(2\le a\le c_s).
\end{aligned}
\end{equation}

\begin{corollary}[Sharpness and minimal state dimension]
\label[corollary]{cor:all-parameters}
Every admissible tuple in \cref{thm:conditional} is realized by
\eqref{eq:mixed-model} with linear drift and one scalar observation.
At fixed $n,r$, every integer permitted by the dimension bounds in
\eqref{eq:universal-bounds} occurs, and both center bounds there are
attained. For fixed $r,c_k,c_s$, allowing maximal rank, the least
state dimension is
\begin{equation}\label{eq:minimal-state-dimension}
 n_{\min}=r+2c_k+c_s.
\end{equation}
If the rank must be nonmaximal, the minimum is
$r+\max\{1,2c_k+c_s\}$.
\end{corollary}
\begin{proof}
In \cref{thm:mixed-realization}, take $r_p=1$, $r_q=r-1$,
$Q=0$ and $g_\ell=0$ for every $\ell$. This realizes every
admissible tuple. With $c_k=0$, letting $c_s$ run from $0$ to
$c(E)$ gives every dimension in \eqref{eq:universal-bounds}
and attains both bounds on the dimension of the center.
The bound $n\ge r+2c_k+c_s$ follows from \cref{thm:conditional}
and is attained with $c_d=0$. Only when $c_k=c_s=0$ does this give
maximal rank. In that case $c_d=1$ gives the smallest admissible
dimension with $r<n$.
\end{proof}

\begin{remark}[The first-order ideal as the nilradical]
\label[remark]{prop:centers}
For the models of \cref{thm:mixed-realization}, $E_{\le1}$ is the
nilradical of $E$ (\cref{app:invariants}). Thus $E_{\le1}$ and
$[E_{\le1},E_{\le1}]=\mathbb{R}1$ are characteristic. Replacing
$L_0$ by a nonzero multiple of $L_0$ plus an element of
$E_{\le1}$ scales the action of $\operatorname{ad}_{L_0}$ on
$Z(E_{\le1})/\mathbb{R}1$ by the same factor. This action is
therefore an invariant of the full algebra up to conjugacy and
nonzero scaling.
\end{remark}
\subsection{Non-Yau realizations}\label{sec:non-yau}
A drift perturbation preserves the action of
$\operatorname{ad}_{L_0}$ on the ideal if the change in $L_0$
commutes with every element of that ideal. The residual
perturbations in \eqref{eq:mixed-model} satisfy this condition.
\begin{lemma}[Preservation under residual perturbations]
\label[lemma]{lem:residual-preservation}
In \eqref{eq:mixed-model}, changing $Q$ and the smooth residual
functions $g_\ell$, while fixing the other coefficients, preserves
the complete bracket table and exact generation from the observations.
The resulting algebras are isomorphic by fixing every first-order
basis element in \eqref{eq:mixed-basis} and mapping the original
$L_0$ to the new one.
\end{lemma}
\begin{proof}
With tildes denoting the modified model, we have
\[
 \widetilde L_0-L_0=
 -\sum_{i=1}^n(\widetilde f_i-f_i)\partial_i
 -\operatorname{div}(\widetilde f-f).
\]
The coefficients depend only on block 6, which no element of
$E_{\le1}$ differentiates. The derivatives in this difference
act only in blocks 3, 5 and 6, whereas the multipliers in the
basis depend only on blocks 1, 2 and 4. Thus the difference
commutes with $E_{\le1}$. The stated map preserves all brackets
and sends each generator to its counterpart.
\end{proof}

For comparison, \citet[Section~4.1]{mitter1982} used a gauge
transformation to recover the oscillator algebra for the scalar
Bene\v{s} model. In a time-dependent scalar model,
\citet[Proposition~4]{hongler2026} related two Zakai densities by
a space--time harmonic factor. The map in
\cref{lem:residual-preservation} fixes the entire ideal pointwise.

\begin{theorem}[Non-Yau realizations]\label[theorem]{thm:non-yau}
Fix $r\ge1$ and nonnegative integers $c_k,c_s,c_d$ with
$c=2c_k+c_s+c_d$ and $n=r+c$. Among the models of
\cref{thm:conditional}, the corresponding ideal type admits a
non-Yau realization if and only if
\begin{equation}\label{eq:non-yau-existence}
 c_d>0\qquad\text{and}\qquad c\ge2.
\end{equation}
When these conditions hold, one such model has
\begin{equation}\label{eq:non-yau-model}
 f(x)=A_{\kappa,c_k}x+e_{r+1}^{(n)}\sin x_n,\qquad h(x)=Cx,
\end{equation}
where $r_p=1$, $Q=0$ and the other coefficients are chosen as in
\cref{sec:mixed-realization}. Its drift is globally Lipschitz.
Every admissible type also admits a linear Yau realization.
\end{theorem}
\begin{proof}
\emph{Necessity.}
By \cref{app:structure}, the coefficient space has dimension
$n-c_d$. Its constant tuples span a subspace of dimension
$\tau\ge r$ with
\[
 n-c_d\le\tau+\lfloor(n-\tau)/2\rfloor.
\]
If $c_d=0$, then $\tau=n$, so the coefficient space consists
of all constant tuples. For each $i$, choose a smooth function $a_0$
with $\partial_i+a_0\in E_{\le1}$. Since
$\operatorname{ad}_{L_0}(\partial_i+a_0)$ belongs to this ideal,
the coefficient of $\partial_j$, namely
$\partial_i f_j+\partial_j a_0$, is constant. Thus for all $i,j,k$,
\[
\begin{aligned}
 0&=\partial_j(\partial_i f_k+\partial_k a_0)
    -\partial_k(\partial_i f_j+\partial_j a_0)\\
  &=\partial_i\Omega_{jk}.
\end{aligned}
\]

If $c_d>0$ and $c\le1$, then $c=c_d=1$. The coefficient space
has dimension $n-1=r$, so $\tau=r$ and all tuples are again
constant. For $i\le r$, take $a_0=-f_i$ since
$\partial_i-f_i\in E_{\le1}$. The coefficient of $\partial_j$
in $\operatorname{ad}_{L_0}(\partial_i-f_i)$ is
$\partial_i f_j-\partial_j f_i=\Omega_{ij}$. Thus the first $r$
rows of $\Omega$ are constant. Skew-symmetry determines the last row.

\emph{Construction.}
Take $r_p=1$, $Q=0$ and set all $g_\ell$ to zero except
$g_{r+1}=\sin x_n$ (\cref{rem:forcing-location}).
Since $c_d>0$ and $c\ge2$, the coordinate $x_n$ is residual
and $r+1<n$. Thus $\Omega_{r+1,n}=-\cos x_n$.
By \cref{thm:mixed-realization,lem:residual-preservation} this
model has the prescribed ideal and the bracket table of the
linear model obtained by setting $g_{r+1}=0$. Its drift is
globally Lipschitz, so the state equation is well posed and
nonexplosive.
\end{proof}

\begin{remark}[Residual variables in the non-Yau construction]
\label[remark]{rem:non-yau-variables}
Let $c_d>0$ and $Q=0$. Set $g_\ell=0$ for $\ell\ne r+1$ and
vary $g_{r+1}$. For each residual
coordinate $x_j$ with $j\ne r+1$,
$\Omega_{r+1,j}=-\partial_j g_{r+1}$. Only these entries and
their skew counterparts can vary. When $c_k+c_s>0$, $x_{r+1}$
lies outside the residual block and one residual variable suffices.
When $c_k=c_s=0$, $x_{r+1}$ is residual. A perturbation depending
on $x_{r+1}$ alone is then a gradient field, so a second residual
variable is necessary.
\end{remark}

For general smooth perturbations, nonexplosion reduces to the
autonomous residual subsystem. Along each residual path the other
coordinates satisfy a linear equation with continuous forcing.

\section{Examples and co-rank extensions}
\label{sec:structure}
Even at fixed state dimension and rank, the dimension of the
algebra alone does not determine its first-order ideal. To see
why, we trace the brackets in four rank-one models and compare
the two that generate six-dimensional algebras.

\subsection{Four ideal types in state dimension three}
\label{sec:n3-rank1}

\begin{table}[!htbp]
\centering
\caption{First-order ideals for $n=3$ and $r=1$. A checkmark denotes existence and a cross denotes nonexistence under
\eqref{eq:order-condition} and \eqref{eq:scalar-commutator-assumption}. References indicate related models or structural results.}
\label{tab:four-cases}
\footnotesize\setlength{\tabcolsep}{2.5pt}
\renewcommand{\arraystretch}{1.23}
\begin{tabular*}{\linewidth}{@{\extracolsep{\fill}}ccclccc@{}}
\toprule
Case & $(c_k,c_s,c_d)$ & $\dim E$ & $E_{\le1}$ & $\dim Z(E_{\le1})$ & Yau type & Non-Yau type\\
\midrule
1 & $(0,0,2)$ & $4$ & $\mathfrak h_3$ & $1$ & $\checkmark$~\citep{jy2020} & $\checkmark$~\citep{jy2020}\\
2 & $(0,1,1)$ & $5$ & $\mathfrak h_3\oplus\mathbb R$ & $2$ & $\checkmark$~(this paper) & $\checkmark$~(this paper)\\
3 & $(0,2,0)$ & $6$ & $\mathfrak h_3\oplus\mathbb R^2$ & $3$ & $\checkmark$~\citep{jyc2013} & $\times$\\
4 & $(1,0,0)$ & $6$ & $\mathfrak h_5$ & $1$ & $\checkmark$~\citep{jyc2013} & $\times$\\
\bottomrule
\end{tabular*}
\end{table}

\begin{corollary}[The three-dimensional rank-one case]
\label[corollary]{cor:n3-rank1}
For $n=3$ and $r=1$, the models of \cref{thm:conditional}
give exactly the four isomorphism types of $E_{\le1}$ listed in
\cref{tab:four-cases}. All four admit linear realizations.
Only Cases~1 and~2 also admit non-Yau realizations.
\end{corollary}
\begin{proof}
The four rows exhaust the nonnegative integer solutions of
$2c_k+c_s+c_d=2$. Each occurs by \cref{thm:mixed-realization},
and only the first two have $c_d>0$ (\cref{thm:non-yau}).
\end{proof}

\emph{A common starting point.}
In \eqref{eq:mixed-model} take $r_p=1$, $r_q=0$ and $\lambda_1=1$,
so the only observation multiplier is $x_1$. Set $Q$ and all
unspecified $g_\ell$ to zero. In Cases~1--3, $f_1=-x_1$, so
the first bracket already yields $\partial_1$ and hence $1$.
\begin{equation}\label{eq:case-steps}
 \operatorname{ad}_{L_0}x_1-x_1=\partial_1,\qquad
 [\partial_1,x_1]=1.
\end{equation}
The next bracket reveals how $x_1$ enters the other drift
components. In Cases~1 and~2 take $\varepsilon\in\{0,1\}$.

\emph{Case 1.}
Only blocks 1 and 6 remain. We have
\[
 f=(-x_1,\varepsilon\sin x_3,0)^\top,\qquad
 \operatorname{ad}_{L_0}\partial_1=x_1-\partial_1.
\]
No new direction appears. The span of $L_0,1,x_1,\partial_1$
is closed, so
\[
 E_{\le1}=\operatorname{span}_{\mathbb{R}}\{1,x_1,\partial_1\},
 \qquad Z(E)=\mathbb{R}1 .
\]

\emph{Case 2.}
Now $x_2$ belongs to block 5 and $x_3$ to block 6. Adding
$x_1$ to the second drift component contributes
$[-x_1\partial_2,\partial_1]=\partial_2$ to the next bracket,
\[
\begin{aligned}
 f&=(-x_1,x_1+\varepsilon\sin x_3,0)^\top,\\
 \operatorname{ad}_{L_0}\partial_1&=x_1-\partial_1+\partial_2.
\end{aligned}
\]
Thus $\partial_2$ is generated and commutes with every basis
element. It adds one direction to both the ideal and the full
center,
\[
\begin{aligned}
 E_{\le1}&=\operatorname{span}_{\mathbb{R}}\{1,x_1,\partial_1,\partial_2\},\\
 Z(E)&=\operatorname{span}_{\mathbb{R}}\{1,\partial_2\}.
\end{aligned}
\]

In both cases the term $-\varepsilon\sin x_3\,\partial_2$ commutes
with each basis element of $E_{\le1}$. Changing $\varepsilon$
therefore changes $\Omega_{23}=-\varepsilon\cos x_3$ and preserves
the bracket table.

\emph{Case 3.}
Both $x_2$ and $x_3$ belong to block 5. With
$f=(-x_1,x_3,x_1)^\top$, we obtain
$\operatorname{ad}_{L_0}\partial_1=x_1-\partial_1+\partial_3$.
Starting each row with $\operatorname{ad}_{L_0}^2x_1-2x_1$
gives the following chains.
\begin{equation}\label{eq:case-chains}
\begin{array}{c@{\qquad}l}
 \text{Case 1} & 0,\\[2pt]
 \text{Case 2} & \partial_2\xrightarrow{\operatorname{ad}_{L_0}}0,\\[2pt]
 \text{Case 3} & \partial_3\xrightarrow{\operatorname{ad}_{L_0}}\partial_2
                     \xrightarrow{\operatorname{ad}_{L_0}}0 .
\end{array}
\end{equation}
In Case~3 both $\partial_2$ and $\partial_3$ are central in
the ideal. Only $\partial_2$ commutes with $L_0$. Hence
\[
\begin{aligned}
 E_{\le1}&=\operatorname{span}_{\mathbb{R}}
              \{1,x_1,\partial_1,\partial_2,\partial_3\},\\
 Z(E)&=\operatorname{span}_{\mathbb{R}}\{1,\partial_2\}.
\end{aligned}
\]

\emph{Case 4.}
Blocks 3 and 4 now supply $x_2$ and $x_3$, respectively.
Choosing $\mu_1=2$ gives
\[
 f=(-x_1+x_3,-3x_1+2x_2+x_3,-2x_3)^\top .
\]
The first bracket gives $\partial_1-x_3$ after subtracting
$x_1$. To separate its contributions to the two pairs, apply
\eqref{eq:mixed-brackets} successively.
\[
\begin{aligned}
 \operatorname{ad}_{L_0}x_1&=x_1+\partial_1-x_3,\\
 \operatorname{ad}_{L_0}^2x_1&=2x_1-3(\partial_2+x_3)-\partial_3,\\
 \operatorname{ad}_{L_0}^3x_1&=2x_1+(\partial_1+\partial_2)\\
 &\quad-8(\partial_2+x_3)-\partial_3 .
\end{aligned}
\]
Subtract the third iterate from the second to cancel $\partial_3$,
then add $\operatorname{ad}_{L_0}x_1-x_1$ to isolate $\partial_2+x_3$.
Back substitution gives
\begin{equation}\label{eq:case-separation}
\begin{aligned}
 4(\partial_2+x_3)
   &=\operatorname{ad}_{L_0}^2x_1-\operatorname{ad}_{L_0}^3x_1\\
   &\quad+\operatorname{ad}_{L_0}x_1-x_1,\\
 \partial_1+\partial_2
   &=\operatorname{ad}_{L_0}x_1-x_1+(\partial_2+x_3),\\
 \partial_3
   &=2x_1-\operatorname{ad}_{L_0}^2x_1-3(\partial_2+x_3).
\end{aligned}
\end{equation}
The ideal and its nonzero brackets up to sign are
\[
\begin{gathered}
 E_{\le1}=\operatorname{span}_{\mathbb{R}}
 \{1,x_1,\partial_1+\partial_2,\partial_2+x_3,\partial_3\},\\
 [\partial_1+\partial_2,x_1]=[\partial_3,\partial_2+x_3]=1.
\end{gathered}
\]
All cross brackets vanish, so $E_{\le1}\simeq\mathfrak h_5$
and $Z(E_{\le1})=Z(E)=\mathbb{R}1$. The derivative parts
$\partial_1+\partial_2,\partial_2,\partial_3$ are independent.
Thus $x_3$ cannot be isolated as a multiplier, and the rank
is still one.

Cases~3 and~4 both give six-dimensional algebras. The extra
directions are central in the ideal in Case~3 and form a second
Heisenberg pair in Case~4. In both cases $1,L_0$ and the four
iterates $\operatorname{ad}_{L_0}^{j}x_1$ $(0\le j\le3)$ give
the basis in \citet[Theorem~4.1(i)]{jyc2013}.

\begin{remark}[Changing the full center at fixed ideal]
\label[remark]{rem:n3-variation}
For a real coefficient $a$, replace $f_2$ in Case~2 by
\begin{equation}\label{eq:n3-nonlinear-family}
 f_2=x_1+ax_2+\varepsilon\sin x_3.
\end{equation}
Equation~\eqref{eq:case-steps} still holds and
$\operatorname{ad}_{L_0}^2x_1-2x_1=\partial_2$.
The only change in the bracket table is
$\operatorname{ad}_{L_0}\partial_2=a\partial_2$.
The ideal remains $\mathfrak h_3\oplus\mathbb{R}$, while the
full center loses $\partial_2$ as soon as $a\ne0$. Hence
the full algebras for $a=0$ and $a\ne0$ cannot be isomorphic.
A six-dimensional example with the ideal of Case~3 and a
one-dimensional full center appears in
\citet[Example~1]{jyc2013}.
\end{remark}

\emph{Relation to earlier constructions.}
When $c_k=c_s=0$, the rank and residual blocks decouple
\citep[Theorem~3.4]{ry}. Both $\Omega$ and $\nabla^2\eta$ are
block diagonal with constant rank blocks. Multiplying any product
of these matrices on the left by an observation row therefore
gives a constant row, as required by \citet{wong}.
For $n\ge3$, let $\gamma$ denote the smooth scalar function in
the co-rank-two model of \citet[Theorem~3.1]{jy2020}. This model
is obtained, after an orthogonal state change, by taking
\[
\begin{gathered}
 c_k=0,\qquad r_p=r=n-2,\\
 r_q=c_s=0,\qquad c_d=2,\\
 Q=\begin{pmatrix}1&\sqrt{n-1}\\\sqrt{n-1}&n-2\end{pmatrix},\\
 g_{n-1}=\gamma(x_{n-1}+\sqrt{n-1}x_n),\quad g_n=0,\\
 \lambda_i=1\ (i<r),\qquad \lambda_r=\sqrt{n-1}.
\end{gathered}
\]
Normalize the original observation rows to obtain the first $r$
coordinate vectors. They are mutually orthogonal, have zero sum
over the last $n-1$ entries and have lengths $\lambda_i$ as above.
Complete the orthonormal basis with the original first coordinate
vector and the normalized sum of the last $n-1$ coordinate vectors.
In these coordinates \cref{thm:mixed-realization} gives
$\dim E=2n-2$ and $Z(E_{\le1})=Z(E)=\mathbb{R}1$. At $n=3$,
$\gamma=0$ and $\gamma=\sin$ realize the first ideal type in
\cref{cor:n3-rank1} with constant and nonconstant Wong matrices,
respectively.
\subsection{Co-rank counts and extensions}
\label{sec:small-corank-examples}
In \cref{tab:four-cases}, precisely the two rows with a residual
coordinate admit non-Yau realizations. The same criterion holds
at every co-rank of at least two. Setting aside one residual
coordinate relates the number of such types to the total count
at the preceding co-rank.

\begin{table}[!htbp]
\caption{First-order ideal types at fixed rank $r\ge1$ and co-ranks one
through four.
A checkmark denotes existence and a cross denotes nonexistence under
\eqref{eq:order-condition} and \eqref{eq:scalar-commutator-assumption}.}
\label{tab:comparison}
\centering
\small
\setlength{\tabcolsep}{2.5pt}
\renewcommand{\arraystretch}{1.12}
\begin{minipage}[t]{0.485\linewidth}
\vspace{0pt}
\centering
\begin{tabular*}{\linewidth}{@{\extracolsep{\fill}}ccccc@{}}
\toprule
\multicolumn{5}{c}{\textbf{Co-ranks 1--3}}\\
Co-rank & $(c_k,c_s,c_d)$ & $\dim E$ & \shortstack{Yau\\type} & \shortstack{Non-Yau\\type}\\
\midrule
$1$ & $(0,0,1)$ & $2r+2$ & $\checkmark$ & $\times$\\
$1$ & $(0,1,0)$ & $2r+3$ & $\checkmark$ & $\times$\\
\midrule
$2$ & $(0,0,2)$ & $2r+2$ & $\checkmark$ & $\checkmark$\\
$2$ & $(0,1,1)$ & $2r+3$ & $\checkmark$ & $\checkmark$\\
$2$ & $(0,2,0)$ & $2r+4$ & $\checkmark$ & $\times$\\
$2$ & $(1,0,0)$ & $2r+4$ & $\checkmark$ & $\times$\\
\midrule
$3$ & $(0,0,3)$ & $2r+2$ & $\checkmark$ & $\checkmark$\\
$3$ & $(0,1,2)$ & $2r+3$ & $\checkmark$ & $\checkmark$\\
$3$ & $(0,2,1)$ & $2r+4$ & $\checkmark$ & $\checkmark$\\
$3$ & $(0,3,0)$ & $2r+5$ & $\checkmark$ & $\times$\\
$3$ & $(1,0,1)$ & $2r+4$ & $\checkmark$ & $\checkmark$\\
$3$ & $(1,1,0)$ & $2r+5$ & $\checkmark$ & $\times$\\
\bottomrule
\end{tabular*}
\end{minipage}\hfill
\begin{minipage}[t]{0.485\linewidth}
\vspace{0pt}
\centering
\begin{tabular*}{\linewidth}{@{\extracolsep{\fill}}ccccc@{}}
\toprule
\multicolumn{5}{c}{\textbf{Co-rank 4}}\\
Co-rank & $(c_k,c_s,c_d)$ & $\dim E$ & \shortstack{Yau\\type} & \shortstack{Non-Yau\\type}\\
\midrule
$4$ & $(0,0,4)$ & $2r+2$ & $\checkmark$ & $\checkmark$\\
$4$ & $(0,1,3)$ & $2r+3$ & $\checkmark$ & $\checkmark$\\
$4$ & $(0,2,2)$ & $2r+4$ & $\checkmark$ & $\checkmark$\\
$4$ & $(0,3,1)$ & $2r+5$ & $\checkmark$ & $\checkmark$\\
$4$ & $(0,4,0)$ & $2r+6$ & $\checkmark$ & $\times$\\
$4$ & $(1,0,2)$ & $2r+4$ & $\checkmark$ & $\checkmark$\\
$4$ & $(1,1,1)$ & $2r+5$ & $\checkmark$ & $\checkmark$\\
$4$ & $(1,2,0)$ & $2r+6$ & $\checkmark$ & $\times$\\
$4$ & $(2,0,0)$ & $2r+6$ & $\checkmark$ & $\times$\\
\bottomrule
\end{tabular*}
\end{minipage}
\end{table}

For each integer $c\ge0$, define the number
\begin{equation}\label{eq:corank-count}
 N(c)=\left\lfloor(c+2)^2/4\right\rfloor .
\end{equation}

\begin{theorem}[Counting at fixed co-rank]
\label[theorem]{thm:corank-count}
In the class of \cref{thm:conditional}, fix integers $r\ge1$ and
$c\ge0$, with $n=r+c$. The first-order ideal types correspond to
the nonnegative integer ordered triples $(c_k,c_s,c_d)$ satisfying
$2c_k+c_s+c_d=c$.
\begin{enumerate}
\item The total number of these triples is $N(c)$.
Every type admits a linear Yau realization.
\item For $c\ge2$, exactly $N(c-1)$ types admit non-Yau
realizations. For $c\le1$ none do.
\end{enumerate}
\end{theorem}
\begin{proof}
For each $0\le c_k\le\lfloor c/2\rfloor$, there are
$c-2c_k+1$ choices of $c_s$, with $c_d=c-2c_k-c_s$ determined.
Thus the total number of triples is
\[
\begin{aligned}
 \sum_{c_k=0}^{\lfloor c/2\rfloor}(c-2c_k+1)
 &=\left(\left\lfloor\frac c2\right\rfloor+1\right)
   \left(c+1-\left\lfloor\frac c2\right\rfloor\right)\\
 &=\left\lfloor\frac{(c+2)^2}{4}\right\rfloor=N(c).
\end{aligned}
\]
\Cref{thm:conditional,thm:mixed-realization} show that every such
triple occurs. Distinct triples give nonisomorphic ideals at fixed
$r,c$, since the dimension of the center determines $c_s$ and
the dimension of the ideal then determines $c_k$, hence $c_d$.
By \cref{thm:non-yau}, non-Yau realizations require $c\ge2$
and $c_d\ge1$. For $c\ge2$, replacing $c_d$ by $c_d-1$ gives
all triples of co-rank $c-1$, so their number is $N(c-1)$.
For $c=0,1$, no type admits a non-Yau realization.
\end{proof}

\Cref{tab:comparison} lists all the triples in \cref{thm:corank-count}
for co-ranks $1,2,3,4$. The respective numbers of ideal
types are $2,4,6,9$, of which $0,2,4,6$ admit non-Yau realizations.
At fixed rank and co-rank, distinct triples in the construction give
nonisomorphic full algebras because their nilradicals differ
(\cref{prop:centers}). For each row admitting both types,
\cref{lem:residual-preservation} gives a linear realization and a
non-Yau realization with isomorphic estimation algebras.

The bijection in the proof has a direct realization. Adding one
residual coordinate increases $c_d$ by one and makes a nonconstant
Wong entry possible without changing any bracket.

\begin{theorem}[Extension from Yau to non-Yau realizations]
\label[theorem]{thm:corank-extension}
For integers $r\ge1$ and $c\ge2$, every linear model
\eqref{eq:mixed-model} of rank $r$ and co-rank $c-1$, with
$Q=g_\ell=0$, extends by one residual coordinate to a non-Yau model
of rank $r$ and co-rank $c$ with an isomorphic estimation algebra.
The extension increases $c_d$ by one and leaves $c_k,c_s$ unchanged.
\end{theorem}
\begin{proof}
Set $n=r+c$ and let $f,h$ be the drift and observation function
on $\mathbb{R}^{n-1}$. Use tildes for the corresponding objects
of the extended model on $\mathbb{R}^n$. Keeping the original
coefficients fixed, set
\begin{equation}\label{eq:corank-extension}
\begin{aligned}
 \widetilde f(x)&=
 \begin{pmatrix}f(x_1,\ldots,x_{n-1})\\0\end{pmatrix}
       +e_{r+1}^{(n)}\sin x_n,\\
 \widetilde h(x)&=h(x_1,\ldots,x_{n-1}).
\end{aligned}
\end{equation}
Since $r+1<n$, the new residual coordinate produces
$\widetilde\Omega_{r+1,n}=-\cos x_n$. Extend the old operators
to $\mathbb{R}^n$ without differentiating $x_n$. The first-order bases in
\eqref{eq:mixed-basis} coincide. The change in the DMZ operator,
$\widetilde L_0-L_0=\tfrac12\partial_n^2-\sin x_n\,\partial_{r+1}$,
commutes with all these elements because none differentiates
$x_n$ or has a multiplier depending on $x_{r+1}$.
Fix the common first-order basis and extend the assignment
\begin{equation}\label{eq:corank-extension-isomorphism}
 E\longrightarrow\widetilde E,\qquad L_0\longmapsto\widetilde L_0
\end{equation}
by linearity. This map preserves all basis brackets and is
bijective by \cref{thm:mixed-realization}.
\end{proof}

Invariance groups can reduce the spatial dimension of the Zakai
equation \citep{cohen1998}. Here the new coordinate acts on the
original drift through $\sin x_n$, yet the extension leaves the
abstract estimation algebra unchanged.

\section{Conclusions}
\label{sec:conclusions}
Under \eqref{eq:order-condition} and
\eqref{eq:scalar-commutator-assumption}, the decomposition
$n-r=2c_k+c_s+c_d$ determines the admissible first-order ideal
types. We realize all of them by varying the linear drift while
keeping $h(x)=x_1$. When $n-r\ge2$ and $c_d>0$, the perturbation in
\eqref{eq:non-yau-model} makes the Wong matrix nonconstant and
preserves the entire bracket table. The resulting Lie algebra
isomorphism fixes $E_{\le1}$ pointwise and sends $L_0$ to the
perturbed DMZ drift operator.

Classifying the full algebras also requires the action of $\operatorname{ad}_{L_0}$
on the ideal. Even its restriction to the center of the ideal can
distinguish nonisomorphic full algebras, as in
\cref{rem:n3-variation}. It remains to characterize the derivations that
arise from filtering models and determine when they yield
isomorphic extensions.
\appendix
\numberwithin{equation}{section}
\section{Proof of the main structure theorem}\label[appendix]{app:structure}
\begin{proof}[Proof of \cref{thm:conditional}]
\emph{1. The first-order ideal and its multipliers.}
Choose orthogonal coordinates with $x_i\in E$ for $i\le r$.
Since $\operatorname{ad}_{L_0}x_1=\partial_1-f_1$ and
$[E_{\le1},x_1]\subseteq\mathbb R1$, Jacobi's identity gives
\[
 [\operatorname{ad}_{L_0}(E_{\le1}),x_1]
 \subseteq [E_{\le1},\partial_1-f_1]\subseteq\mathbb R1.
\]
By \eqref{eq:order-condition}, any nonzero $L_0$ component
in $\operatorname{ad}_{L_0}(E_{\le1})$ would contribute a
nonzero $\partial_1$ term to the bracket with $x_1$. This proves
that $E_{\le1}$ is an ideal.

For $\sum_{i=1}^n a_i(x)\partial_i+a_0(x)\in E_{\le1}$, the
second-order part of its bracket with $L_0$ vanishes. Comparing
the coefficients of $\partial_i\partial_j$ gives the Euclidean
Killing equations
\[
 \partial_i a_j+\partial_j a_i=0\qquad(1\le i,j\le n).
\]
Differentiating and cycling the indices gives
$\partial_i\partial_j a_k=0$ for all $i,j,k$. Thus each $a_i$
for $i\ge1$ is affine, and the Jacobian of
$(a_1,\ldots,a_n)$ is a constant skew-symmetric matrix.
For a multiplier $\phi\in E_{\le0}$, the differential part of
$\operatorname{ad}_{L_0}\phi$ is
$\sum_i(\partial_i\phi)\partial_i$. The same equations give
$\partial_i\partial_j\phi=0$ for all $i,j$. Hence every multiplier
is affine and $E_{\le0}=\operatorname{span}_{\mathbb{R}}\{1,x_1,\ldots,x_r\}$.

\emph{2. The commutator pairs and the decomposition.}
The alternating form in \eqref{eq:scalar-commutator-form} satisfies
$\ker\omega=Z(E_{\le1})/\mathbb{R}1$ and has even rank.
The classes of $\partial_i-f_i$ and $x_i$ for $1\le i\le r$
span a nondegenerate subspace of dimension $2r$, since
$[\partial_i-f_i,x_j]=\delta_{ij}1$ and $[x_i,x_j]=0$. Thus
$c_k=\tfrac12\operatorname{rank}\omega-r\ge0$.
The normal form of an alternating bilinear form splits the quotient
into $r+c_k$ nondegenerate pairs and a radical of dimension $c_s$.
Lifting a symplectic basis and a radical basis gives
$E_{\le1}\simeq\mathfrak h_{2(r+c_k)+1}\oplus\mathbb{R}^{c_s}$ and
$Z(E_{\le1})\simeq\mathbb{R}1\oplus\mathbb{R}^{c_s}$.

\emph{3. The parameter bound and the full center.}
Two elements of $E_{\le1}$ have the same differential part
precisely when their difference lies in $E_{\le0}$. Thus the
coefficient space has dimension
$\dim E_{\le1}-\dim E_{\le0}=r+2c_k+c_s$.
Its constant tuples form a subspace of dimension $\tau\ge r$,
since $\partial_i-f_i$ has differential part $\partial_i$ for $i\le r$.

In brackets within $E_{\le1}$, multiplication terms contribute
only to order zero. Hence the differential parts commute by
\eqref{eq:scalar-commutator-assumption}. Their coefficients are
affine by Step~1, so the skew-symmetric Jacobians commute.
Commutation with the constant differential parts forces each
Jacobian to annihilate the $\tau$-dimensional subspace of
constant tuples and thus to preserve its orthogonal complement.

On this complement, the pairwise products of the Jacobians,
including their squares, are commuting real symmetric matrices.
Every Jacobian preserves their joint eigenspaces. On each such
eigenspace, a nonzero restriction is invertible since its square
is a negative scalar multiple of the identity. Its product with
any other restriction is scalar, so all restrictions are
proportional. Each eigenspace with a nonzero restriction has
dimension at least two and contributes at most one parameter.
Since exactly the constant tuples have zero Jacobian,
\[
 r+2c_k+c_s\le\tau+\left\lfloor\frac{n-\tau}{2}\right\rfloor\le n.
\]
Hence $2c_k+c_s\le n-r$ and the coefficient space has dimension
$n-c_d$ by \eqref{eq:corank-decomposition}.
The ideal property and \eqref{eq:order-condition} give the
semidirect product and $\dim E=2(r+c_k)+c_s+2$.
Finally, $[Z(E),x_1]=0$ excludes any nonzero $L_0$ component
in the center by the same comparison of $\partial_1$ coefficients.
Thus $Z(E)$ consists exactly of the elements of $Z(E_{\le1})$
annihilated by $\operatorname{ad}_{L_0}$.
\end{proof}

\section{Proof of exact generation}
\label[appendix]{app:mixed-generation}
\begin{proof}[Proof of \cref{thm:mixed-realization}]
\emph{Closure and independence.}
For $1\le i\le n-c_d$,
$\partial_i$ differentiates a nonresidual coordinate. Hence
$\partial_i g_\ell=0$ for every $\ell$, so
$\partial_i f_j=(A_{\kappa,c_k})_{ji}$ and
$\partial_i\operatorname{div}f=0$. The product rule gives
\begin{equation}\label{eq:coefficient-action}
\begin{aligned}
\operatorname{ad}_{L_0}x_i&=\partial_i-f_i,\\
 \operatorname{ad}_{L_0}\partial_i&=\sum_{j=1}^n(A_{\kappa,c_k})_{ji}\partial_j
                +(C^\top Cx)_i .
\end{aligned}
\end{equation}
These identities hold in the ambient algebra of differential
operators. Substituting the combinations in \eqref{eq:mixed-basis}
gives \eqref{eq:mixed-brackets}--\eqref{eq:brackets-hidden}.
Within the proposed ideal, only a derivative acting on its
matching coordinate contributes to a bracket, giving
\eqref{eq:mixed-pairs}. Thus the span of \eqref{eq:mixed-basis}
is a Lie algebra containing the generators of $E$.
To check independence, consider a vanishing
linear combination of \eqref{eq:mixed-basis}. Comparing the
coefficients of $\partial_1^2$ eliminates $L_0$. Comparing
those of $\partial_1$ then eliminates $\partial_1+\sum_{j=1}^{c_k}\partial_{r+j}$.
The coefficients of $\partial_i$ for $2\le i\le r$ vanish
separately. Comparing $\partial_{r+j}$ eliminates
$\partial_{r+j}+x_{r+c_k+j}$ for each $j$. The remaining
derivatives and $1,x_1,\ldots,x_r$ are linearly independent.

\emph{Generation from the observations.}
Closure shows that $E$ lies in the span of
\eqref{eq:mixed-basis}. For the reverse inclusion we recover
the listed operators from the observations and $L_0$.
The observations give \mbox{$x_i=\lambda_i^{-1}h_i$} for $i\le r_p$,
$1=[\operatorname{ad}_{L_0}x_1,x_1]$, and
$\partial_i=\operatorname{ad}_{L_0}x_i-x_i$ for $2\le i\le r_p$.
Order the remaining coupled directions in five blocks,
starting with $x_1$,
\begin{equation}\label{eq:mixed-coupled-order}
\begin{gathered}
 (x_1,x_{r_p+1},\ldots,x_r),\\
 (\partial_{r+j}+x_{r+c_k+j})_{j=1}^{c_k},\quad
 (\partial_{r+c_k+j})_{j=1}^{c_k},\\
 \Bigl(\partial_1+\sum_{j=1}^{c_k}\partial_{r+j},
           \partial_{r_p+1},\ldots,\partial_r\Bigr),\\
 (\partial_{r+2c_k+a})_{a=1}^{c_s}.
\end{gathered}
\end{equation}
The first and fourth blocks both have size $d=r_q+1$.
The matrix $A_{\mathrm c}$ coupling the corresponding
coordinates is
\[
 A_{\mathrm c}=\begin{pmatrix}
 -1&\kappa(e_1^{(r_q)})^\top\\0&J_{r_q}(-1)
 \end{pmatrix},
 \qquad A_{\mathrm c}=(-1)\quad\hbox{if }r_q=0.
\]
Form the coefficient columns of $\operatorname{ad}_{L_0}$ in
the order \eqref{eq:mixed-coupled-order}. In the column for
$\partial_1+\sum_{j=1}^{c_k}\partial_{r+j}$ alone, subtract
the contribution of $\lambda_1^2x_1$. By
\eqref{eq:mixed-brackets}--\eqref{eq:brackets-hidden}, this gives
\begin{equation}\label{eq:mixed-coefficient-matrix}
 {\setlength{\arraycolsep}{3pt}\begin{pmatrix}
 -A_{\mathrm c}^{\top}&0&0&0&0\\
 -\mathbf1_{c_k}(e_1^{(d)})^\top&\Lambda_{c_k}&0&0&0\\
 0&I_{c_k}&-\Lambda_{c_k}&0&0\\
 I_d&0&e_1^{(d)}\mathbf1_{c_k}^\top&A_{\mathrm c}&0\\
 0&0&0&e_{c_s}^{(c_s)}(e_1^{(d)})^\top&J_{c_s}(0)
\end{pmatrix}}.
\end{equation}
Omit the two mixed blocks if $c_k=0$ and the last block if $c_s=0$.
No direction in \eqref{eq:mixed-coupled-order} differentiates
a residual coordinate, so $c_d$ does not enter the matrix.

Starting with the first coordinate vector, form $2d+2c_k+c_s$
columns by successive multiplication by
\eqref{eq:mixed-coefficient-matrix}. They span the same space as
the coefficient columns of
\begin{equation}\label{eq:mixed-krylov}
 x_1,\quad\operatorname{ad}_{L_0}x_1,\quad\ldots,\quad
 \operatorname{ad}_{L_0}^{\,2d+2c_k+c_s-1}x_1.
\end{equation}
Indeed, the subtraction changes the image of any combination
by a multiple of $x_1$. Inductively, at each step the resulting
column differs from the corresponding column in
\eqref{eq:mixed-krylov} by a combination of earlier columns.

\emph{Controllability.}
The matrix in \eqref{eq:mixed-coefficient-matrix} is block
lower triangular with triangular diagonal blocks, so all its
eigenvalues are real. By the Hautus criterion~\citep{hautus1969},
it suffices to rule out a real left eigenvector orthogonal to
the first coordinate vector. For an eigenvalue $t$, write the
transpose of such a vector in blocks $u,\alpha,\beta,v,z$ as in
\eqref{eq:mixed-coupled-order}. Then $u_1=0$.
For $1\le j\le c_k$, eliminating $\beta_j=(t-\mu_j)\alpha_j$
from $(t+\mu_j)\beta_j=v_1$ gives the second equation below.
Omit terms involving $z$ if $c_s=0$.
\[
\begin{aligned}
 (tI_d+A_{\mathrm c})u&=v-e_1^{(d)}\sum_{j=1}^{c_k}\alpha_j,\\
 (t^2-\mu_j^2)\alpha_j&=v_1\qquad(1\le j\le c_k),\\
 (tI_d-A_{\mathrm c}^\top)v&=e_1^{(d)}z_{c_s},\\
 tz&=J_{c_s}(0)^\top z .
\end{aligned}
\]

The last two equations force $z=v=0$ unless $t=0$ or $t=-1$.
We treat these two cases first.

\emph{Case $t=0$.}
Take the inner product of the first equation with $v$.
The left side vanishes since $A_{\mathrm c}^\top v$ is a
multiple of $e_1^{(d)}$ and $u_1=0$. The second equation gives
\[
 0=v^\top v+v_1^2\sum_{j=1}^{c_k}\frac{1}{\mu_j^2}.
\]
Hence $v=0$ and $\alpha=\beta=0$. The last two equations then
give $z=0$, and invertibility of $A_{\mathrm c}$ gives $u=0$.

\emph{Case $t=-1$.}
Here $z=0$ and only the last component of $v$ can be nonzero.
If $d>1$, then $v_1=0$ and $\alpha=\beta=0$ since $\mu_j>1$.
Starting with $u_1=0$, the first $d-1$ rows of
$(A_{\mathrm c}-I_d)u=v$ give $u_2=\cdots=u_d=0$ successively
because $\kappa\ne0$. The last row gives $v_d=0$.

If $d=1$, then $u=0$ and the first two
equations reduce to
\[
 0=v_1\left(1+\sum_{j=1}^{c_k}\frac{1}{\mu_j^2-1}\right).
\]
Thus $v_1=0$ and again $\alpha=\beta=0$.

\emph{All other eigenvalues.}
Here $z=v=0$. If $t=1$, then
$\alpha=\beta=0$ since $\mu_j>1$. Only the first component
of a vector in $\ker(I_d+A_{\mathrm c})$ can be nonzero,
so $u_1=0$ gives $u=0$. If $t\ne1$, back substitution in the last $d-1$ rows
of the first equation gives $u_2=\cdots=u_d=0$ when $d>1$.
Since $u_1=0$, the first row gives $\sum_j\alpha_j=0$. The $\mu_j$ are positive and distinct,
so at most one $\alpha_j$ can be nonzero. Thus
$\alpha=\beta=0$.

Thus the coefficient columns of \eqref{eq:mixed-krylov} have
full rank $2d+2c_k+c_s$. They recover every direction in
\eqref{eq:mixed-coupled-order}, completing the generation of
\eqref{eq:mixed-basis}.

\emph{Rank, pairs, and centers.}
Independence of the derivative vectors leaves precisely
$1,x_1,\ldots,x_r$ as a basis of $E_{\le0}$.
The $r+c_k$ pairs in \eqref{eq:mixed-pairs} share the central
element $1$ and commute across pairs. The derivatives
$\partial_{r+2c_k+a}$ for $1\le a\le c_s$ span the abelian
summand. This gives the ideal and its center in
\eqref{eq:mixed-invariants}. By \cref{thm:conditional}, the full
center is the kernel of $\operatorname{ad}_{L_0}$ on $Z(E_{\le1})$.
By \eqref{eq:brackets-hidden}, only $\partial_{r+2c_k+1}$
joins the scalar direction when $c_s>0$.
\end{proof}

\section{Nilradical of the constructed algebras}
\label[appendix]{app:invariants}

\begin{proof}[Proof of \cref{prop:centers}]
The ideal $E_{\le1}$ is two-step nilpotent. Its center is
invariant under $\operatorname{ad}_{L_0}$ by Jacobi's identity.
On the quotient $E_{\le1}/Z(E_{\le1})$,
\eqref{eq:mixed-brackets}--\eqref{eq:brackets-rank-chain} give
\[
 \operatorname{tr}(\operatorname{ad}_{L_0}^{\,2})=
 2r+2\sum_{i=1}^{r_p}\lambda_i^2
     +2\sum_{j=1}^{c_k}\mu_j^2>0.
\]
The diagonal entries contribute $2r+2\sum_j\mu_j^2$. The only
nonzero products of opposite off-diagonal entries come from the
$r_p$ observed pairs and contribute $2\sum_i\lambda_i^2$.

If a nilpotent ideal were not contained in $E_{\le1}$,
it would contain an element with $L_0$ coefficient one.
Taking the bracket with this element maps $E_{\le1}$ into
that ideal. Repeated brackets must therefore vanish by
nilpotence. On the quotient, however, this action agrees with
$\operatorname{ad}_{L_0}$ because
$[E_{\le1},E_{\le1}]=\mathbb R1$. The positive trace of its
square rules out nilpotence. Hence every nilpotent ideal lies
in $E_{\le1}$.
\end{proof}

\section*{Funding}
\begingroup\small\raggedright
Wenhui Dong received support from the Guangxi Natural Science
Foundation (2025GXNSFBA069585), the National
Natural Science Foundation of China (12201376 and 12661096),
the Second Batch Guangxi Support Program for Emerging Talents
from 2025 to 2030, and the Guangxi Science and Technology Base
and Talent Project (AD22080047).
Jiayi Kang was supported by the National Natural
Science Foundation of China (12601880 and 42450242).
Stephen S.-T. Yau was supported by the National
Natural Science Foundation of China (42450242) and
the Tsinghua University Education Foundation.

\endgroup
\section*{Declaration of competing interest}
\begingroup\small\raggedright
The authors declare that they have no competing interests.

\endgroup

\clearpage
% Keep underscores literal in reference links on older TeX installations.
\makeatletter
\newcommand{\PrintBibURL}[1]{\@tfor\biburlchar:=#1\do{\biburlchar\if\biburlchar/\allowbreak\fi}}
\renewcommand{\url}[1]{\href{#1}{\expandafter\PrintBibURL\expandafter{\detokenize{#1}}}}
\makeatother

\end{document}